\documentclass[11pt,a4paper]{article}

\usepackage[utf8]{inputenc}
\usepackage[T1]{fontenc}
\usepackage{lmodern}
\usepackage{textcomp}
\usepackage[margin=2.5cm]{geometry}
\usepackage{microtype}
\usepackage{amsmath,amsfonts,amssymb,amsthm}
\usepackage{booktabs}
\usepackage{tabularx}
\usepackage{array}
\usepackage{xcolor}
\usepackage[square]{natbib}
\usepackage{xurl}
\usepackage[colorlinks,allcolors=blue!60!black]{hyperref}

\newcolumntype{L}[1]{>{\raggedright\arraybackslash\hsize=#1\hsize}X}

\newcommand{\pct}{\,\%}
\DeclareRobustCommand{\case}[1]{{\let\origus\_\def\_{\origus\allowbreak}\texttt{#1}}}
\newcommand{\Ap}{A$'$}
\title{Multiple local optima in eight unmodified PGLib-OPF benchmark cases}
\author{Frederik Geth\textsuperscript{1,*}, Fran\c{c}ois Pacaud\textsuperscript{2}, Sleiman Mhanna\textsuperscript{3}\\[1.5ex]
  \small \textsuperscript{1}School of Electrical Engineering and Computer Science,\\
  \small The University of Queensland, Springfield, Australia\\[0.5ex]
  \small \textsuperscript{2}Centre Automatique et Syst\`emes, Mines Paris -- PSL, Paris, France\\[0.5ex]
  \small \textsuperscript{3}Department of Electrical and Electronic Engineering,\\
  \small The University of Melbourne, Melbourne, Australia\\[0.5ex]
  \small \textsuperscript{*}Corresponding author: \texttt{f.geth@uq.edu.au}}
\date{23 December 2026}

\begin{document}
\maketitle

\begin{abstract}
We report multiple locally optimal solutions of the AC optimal power flow problem in eight instances of PGLib-OPF v23.07, the standard benchmark library, used without modification. On seven instances a second solution costs 0.56\pct{} to 30.2\pct{} more than the library's reported solution and differs from it by 1.9 to 17.2~GW of redispatch. On two instances we give a point slightly cheaper than the one that matches the reported objective. One instance, \case{case1888\_rte}, derives from data of the French transmission network; of the instances with a large gap it is the closest to a real network. All 27 published points are feasible and stationary for PowerModels.jl's ACPPowerModel OPF, to Ipopt's tolerance and with no bound relaxation. The second-order necessary condition for a local minimum holds to rounding at 25 of them and is inconclusive at two. We publish every point with scripts that check it against the unmodified library data, at \url{https://github.com/frederikgeth/pglib-opf-local-optima}. We leave the question of how such points are found to later work, and invite others to find more.
\end{abstract}

\section{Introduction}

AC-OPF is nonconvex, so a local solver returns a local optimum that depends on its starting point and algorithmic settings. Multiple local optima are well documented on small or deliberately modified networks, collected in the Edinburgh local-optima archive \citep{bukhsh2013}. On the benchmark instances that the community actually uses to compare solvers, the evidence has pointed the other way: a study of PGLib-OPF v18.08 up to 3,120 buses ``did not observe multiple locally optimal solutions'' \citep{venzke2019}.

This note shows that unmodified PGLib-OPF v23.07 \textit{does} contain them. It makes three claims, each checkable from the published files:
\begin{enumerate}
  \item Seven instances have a second point B that is feasible and stationary, satisfies the second-order necessary condition for a local minimum to rounding, and costs 0.56\pct{} to 30.2\pct{} more than the point A at the library's reported objective.
  \item These points belong to the formulation most people run, PowerModels.jl's ACPPowerModel, and are not artefacts of our own model: Ipopt, warm-started from any of them in that model with tight options, returns the same point. With default options it stays at B on six of the seven instances, and moves to a neighbour of B on the seventh.
  \item The reported objective is not always the cheapest known. On \case{case1888\_rte\_\_sad} and \case{case13659\_pegase\_\_api} we publish a point that is $3.5\times10^{-6}$ and $1.3\times10^{-5}$ cheaper, in relative terms, than the point matching the reported objective. On the other six instances the reported objective is the cheapest we know.
\end{enumerate}

We use ``local optimum'' for a feasible and stationary point at which the checks of Section~\ref{sec:verification} do not refute the second-order necessary condition. The checks are numerical. A positive smallest eigenvalue of the reduced Hessian would show that a point is a strict local minimum. That is the case at no published point: the reduced Hessian has zero eigenvalues at every one, so each lies on a set of equal-cost solutions (Section~\ref{sec:results}). The note does not explain how the points were found, does not prove any point is globally optimal, and does not claim the list is complete.

\section{Instances and formulation}

All instances are taken unchanged from PGLib-OPF v23.07 \citep{babaeinejad2019}. They are the typical operating condition of \case{case1888\_rte}, \case{case20758\_epigrids} and \case{case30000\_goc}; the small-angle-difference (sad) variant of \case{case179\_goc}, \case{case1888\_rte} and \case{case30000\_goc}; and the active-power-increase (api) variant of \case{case13659\_pegase} and \case{case20758\_epigrids}. The repository records the SHA-256 of each file it checks against.

The formulation is PowerModels.jl's \citep{coffrin2018powermodels} ACPPowerModel OPF in polar voltage coordinates, with the library's generation costs, voltage and generator bounds, thermal (apparent power) limits on both branch ends and angle-difference limits. PowerModels' \texttt{parse\_file} moves the reference bus of both \case{case1888\_rte} variants from bus 1320 to bus 1675, so tools that keep bus 1320 must rotate all angles by a constant before comparing.

\case{case1888\_rte} derives from RTE's French transmission network data \citep{josz2016}. PGLib kept its topology, impedances, loads, generator limits and voltage limits, replaced its costs and part of its thermal ratings, and added angle-difference limits. \case{case13659\_pegase} comes from the same source and represents the European high-voltage network. The goc and epigrids cases are synthetic networks. Of the seven instances with a second solution B, \case{case1888\_rte} is therefore the closest to a real network. We say closest, not real, because the costs and part of the limits are the benchmark's.

All numbers were computed with Julia 1.12.6, PowerModels.jl 0.21.7, JuMP 1.32.1 and Ipopt 3.14.20 \citep{wachter2006ipopt} (via Ipopt.jl 1.17.0) with the MUMPS linear solver. By default Ipopt relaxes every bound by $10^{-8}$ in relative terms (\texttt{bound\_relax\_factor}). We set that factor to 0 throughout, so every variable is within its bounds as the instance states them, and every objective in this note is for the problem as stated.

\section{The solutions}
\label{sec:solutions}

Seven instances have a point A at PGLib's reported objective, to the five digits the library prints, and a second point B whose cost is 0.56\pct{} to 30.2\pct{} higher (Table~\ref{tab:solutions}). B is a different dispatch, not a small perturbation of A: between 1.9 and 17.2~GW is redispatched.

\begin{table}[!tb]
  \centering
  \small
  \caption{Point A at the reported objective and second point B. Redispatch is the sum of the output increases over all units from A to B. A unit swaps if it is at $P_{\min}$ at one point and at $P_{\max}$ at the other. A flow limit binds if the apparent power at either branch end is at its rating.}
  \label{tab:solutions}
  \setlength{\tabcolsep}{4pt}
  \begin{tabularx}{\textwidth}{@{}>{\raggedright\arraybackslash}p{3.6cm}rrrr>{\raggedright\arraybackslash}X@{}}
    \toprule
    Instance & Buses & A (\$/h) & B (\$/h) & Gap & What B changes \\
    \midrule
    \case{case179\_goc\_\_sad} & 179 & 762,532.54 & 788,698.54 & $+3.43\pct$ & 1.9~GW redispatched among 11 units \\
    \addlinespace
    \case{case1888\_rte} & 1,888 & 1,402,530.92 & 1,462,613.85 & $+4.28\pct$ & 7.7~GW redispatched; 62 units swap; 27 flow limits bind against 19 at A \\
    \addlinespace
    \case{case1888\_rte\_\_sad} & 1,888 & 1,413,923.05 & 1,462,835.95 & $+3.46\pct$ & 5.9~GW redispatched; 45 units swap; 27 flow limits bind against 20 at A \\
    \addlinespace
    \case{case20758\_epigrids} & 20,758 & 2,618,635.69 & 2,640,136.04 & $+0.82\pct$ & 6.9~GW redispatched; 39 units swap; 3 flow limits bind against none at A \\
    \addlinespace
    \case{case20758\_epigrids\_\_api} & 20,758 & 3,126,508.30 & 3,160,903.72 & $+1.10\pct$ & 8.2~GW redispatched; 29 units swap; 226~MW of zero-cost generation curtailed; 23 flow limits bind only at B and 12 only at A \\
    \addlinespace
    \case{case30000\_goc} & 30,000 & 1,142,331.61 & 1,487,045.21 & $+30.18\pct$ & 17.2~GW redispatched; 760 units swap; 18.4~GW of zero-cost generation curtailed, and total generation falls by 1.7~GW \\
    \addlinespace
    \case{case30000\_goc\_\_sad} & 30,000 & 1,309,979.07 & 1,317,260.93 & $+0.56\pct$ & 3.2~GW redispatched; 92 units swap \\
    \bottomrule
  \end{tabularx}
\end{table}

The repository holds 13 further points, on these instances and on one more. Table~\ref{tab:checks} lists all 27.

\paragraph{A third level on \case{case1888\_rte}.} Point C costs 1,462,907.59~\$/h, 293.74~\$/h above B. It differs from B by 1.5~GW of redispatch among 23 units, 14 of which swap between $P_{\min}$ and $P_{\max}$; the same 27 flow limits bind.

\paragraph{A cheaper point on \case{case1888\_rte\_\_sad}.} Point \Ap{} (\texttt{Aprime} in the files) costs 1,413,918.11~\$/h, 4.94~\$/h below A. The two differ by about 80~MW of redispatch among five units. Both round to the objective PGLib reports.

\paragraph{Four points on \case{case13659\_pegase\_\_api}.} This instance has no higher-cost solution B. It has four points within 269.18~\$/h ($2.9\times10^{-5}$) of each other: \Ap{} at 9,385,711.45, A at 9,385,830.84, A1 at 9,385,861.25 and A2 at 9,385,980.63~\$/h. Solution A matches PGLib's reported objective ($9.3858\times10^{6}$); \Ap{} is 119.39~\$/h cheaper and reads $9.3857\times10^{6}$ at the same five digits. The points differ in two small voltage pockets (buses 12137 to 12140, and buses 12131, 12132, 5090 and their neighbours), each of which sits at the top or at the bottom of its voltage band. The four points are the four combinations, and the pocket costs add: A2 is \Ap{} plus $119.39 + 149.79$~\$/h. Less than 12~MW of active power is redispatched between any of them and \Ap{}, and the same flow limits bind.

\paragraph{Clusters on the 30,000-bus instances.} On both 30,000-bus instances B sits in a cluster of nearby points with slightly different objectives. On \case{case30000\_goc} the cluster is B, C, D and E, within 40.15~\$/h ($2.7\times10^{-5}$) of each other; D is the cheapest, and the others differ from it by 53 to 146~MW of redispatch. On \case{case30000\_goc\_\_sad} it is B to F, within 19.45~\$/h ($1.5\times10^{-5}$); B is the cheapest, and the others differ from it by 18 to 98~MW. We publish each cluster and count it as one second solution.

Point E of \case{case30000\_goc\_\_sad} is better read as a shoulder of B's basin than as a separate local optimum. We computed a cost profile from E to B by fixing the projection of the generator outputs onto the direction from E to B at successive steps and re-optimising. The cost rises only 0.0043~\$/h ($3\times10^{-9}$ in relative terms) above E before it falls to B, 0.88~\$/h below. E stays in the repository because it passes all four checks.

\section{Optimality conditions}
\label{sec:conditions}

In polar coordinates and after adding slack variables to the inequality constraints, the optimal power flow problem is a nonlinear program in standard form:
\begin{equation}
  \label{eq:nlp}
  \begin{aligned}
    \min_{x \in \mathbb{R}^n} & \; f(x) \\
    \text{s.t.} \quad & c(x) = 0 \; , \; x \geq 0 \; .
  \end{aligned}
\end{equation}
We write $(x, y, z)$ for a primal-dual solution of \eqref{eq:nlp}, with $y \in \mathbb{R}^m$ the multiplier of the equality constraints and $z \in \mathbb{R}^n$ the multiplier of the bounds.

\paragraph{First order (KKT).}
The point $(x, y, z)$ satisfies the KKT conditions of \eqref{eq:nlp} if
\begin{equation}
  \label{eq:kkt}
\begin{aligned}
  & \nabla f(x) + J(x)^\top y - z = 0 \;, \\
  & c(x) = 0 \; ,\\
  & 0 \leq x \perp z \geq 0 \;,
\end{aligned}
\end{equation}
where $J(x)$ is the Jacobian of $c$ at $x$ and $\perp$ means that $x_i z_i = 0$ for all $i=1, \cdots, n$. In floating-point arithmetic we measure the residuals of \eqref{eq:kkt} instead. Ipopt applies a similar test in its stopping criterion, but on a scaled problem and with a positive barrier parameter; our scripts evaluate feasibility and stationarity on the original, unscaled model.

\paragraph{Constraint qualification (LICQ).}
The linear independence constraint qualification holds at $x$ if the gradients of the active constraints are linearly independent. The multipliers $(y, z)$ that satisfy \eqref{eq:kkt} are then unique. Where LICQ fails, the second-order tests below use the multipliers Ipopt returns.

\paragraph{Second order.}
Let $W = \nabla^2_{xx} \ell(x, y)$ be the Hessian of the Lagrangian and $Z$ a basis of the null space of the Jacobian of the active constraints. If $x$ is a local minimum at which LICQ and strict complementarity hold, the reduced Hessian $Z^\top W Z$ is positive semidefinite: this is the second-order necessary condition. If $Z^\top W Z$ is positive definite at a KKT point, the point is a strict local minimum: this is the second-order sufficient condition. A KKT point whose reduced Hessian is positive semidefinite with zero eigenvalues satisfies the necessary condition, and the second-order test alone does not decide whether it is a local minimum, strict or not.

An interior-point solution has slack-times-multiplier of about $10^{-8}$ on every inequality, so it does not identify the active set exactly. Our script treats a constraint as active if its slack is at most $10^{-6}$, and as strongly active if its multiplier is also at least $10^{-3}$. It repeats the eigenvalue computation with every constraint of slack up to $10^{-5}$, $10^{-4}$ and $10^{-3}$ treated as active. The true critical cone lies between these subspaces when constraints in that band are weakly active.

\section{Verification in PowerModels}
\label{sec:verification}

The repository applies four checks to every point. \path{verify.jl} runs the first three with one command per instance, and \path{second_order.jl} runs the fourth for one point.
\begin{enumerate}
  \item \textbf{Data.} The network stored with the point equals the one PowerModels builds from the PGLib file, in every field except the solution. The largest difference is $9.1\times10^{-13}$, a rounding difference in a cost coefficient.
  \item \textbf{Feasibility.} PowerModels' AC-OPF is built on the PGLib file and every constraint is evaluated at the point. The largest violation over the 27 points is $8.9\times10^{-10}$ (pu), the residual of a power-balance equation.
  \item \textbf{Restart.} Ipopt is warm-started from the point twice: with polish options (\texttt{tol} $10^{-9}$, \texttt{mu\_init} $10^{-6}$, \texttt{bound\_push} and \texttt{bound\_frac} $10^{-8}$) and with default options, both with \texttt{bound\_relax\_factor} 0. Ipopt ``stays'' if it returns the same objective to $10^{-7}$ in relative terms, which is below the smallest gap between two published points of one instance ($6.7\times10^{-7}$). Staying under the polish options shows that the point is stationary. It does not show that the point is a minimum, because Ipopt started at a saddle point with a small barrier parameter would stay too. The restart with default options is reported for information and does not decide whether a point passes.
  \item \textbf{Second order.} The script polishes the point in PowerModels' model and measures stationarity. It eliminates the branch flow variables, tests LICQ by the rank of the active rows (sparse QR), and computes all eigenvalues of the reduced Hessian of the Lagrangian on the strongly active set. The necessary condition holds to rounding if no eigenvalue is below $-10^{-6}$ times the largest. The script then removes the exact symmetries of the model, which are reactive power moved between generators on one bus and active power moved between same-bus generators with identical linear cost, and counts the near-zero eigenvalues that remain. The sufficient condition is established, up to those symmetries, if LICQ holds and none remain.
\end{enumerate}

All checks are in floating point. Nothing is interval-certified.

\section{Results of the checks}
\label{sec:results}

All 27 points pass checks 1 to 3. Check 4 and the default restart differ by point (Table~\ref{tab:checks}).

\begin{table}[!tbp]
  \centering
  \small
  \caption{The 27 published points. SONC: second-order necessary condition, to rounding. Zeros: near-zero eigenvalues of the reduced Hessian that remain after the exact symmetries are removed. Default restart: outcome of an Ipopt warm start from the point with default options and no bound relaxation.}
  \label{tab:checks}
  \setlength{\tabcolsep}{5pt}
  \begin{tabular}{@{}llrllrl@{}}
    \toprule
    Instance & Point & Objective (\$/h) & LICQ & SONC & Zeros & Default restart \\
    \midrule
    \case{case179\_goc\_\_sad} & A & 762,532.54 & holds & holds & 1 & stays \\
     & B & 788,698.54 & holds & holds & 1 & stays \\
    \addlinespace
    \case{case1888\_rte} & A & 1,402,530.92 & holds & holds & 30 & stays \\
     & B & 1,462,613.85 & holds & holds & 27 & stays \\
     & C & 1,462,907.59 & holds & holds & 27 & moves to A \\
    \addlinespace
    \case{case1888\_rte\_\_sad} & \Ap & 1,413,918.11 & holds & holds & 30 & moves to A \\
     & A & 1,413,923.05 & holds & holds & 30 & stays \\
     & B & 1,462,835.95 & holds & holds & 27 & stays \\
    \addlinespace
    \case{case13659\_pegase\_\_api} & \Ap & 9,385,711.45 & holds & holds & 169 & moves to A \\
     & A & 9,385,830.84 &  holds & holds & 169 & moves to \Ap \\
     & A1 & 9,385,861.25 &  holds & holds & 169 & moves to \Ap \\
     & A2 & 9,385,980.63 &  holds & holds & 169 & moves to A \\
    \addlinespace
    \case{case20758\_epigrids} & A & 2,618,635.69 & holds & holds & 2 & stays \\
     & B & 2,640,136.04 & holds & holds & 2 & stays \\
    \addlinespace
    \case{case20758\_epigrids\_\_api} & A & 3,126,508.30 & fails & holds & 2 & stays \\
     & B & 3,160,903.72 & fails & holds & 0 & stays \\
    \addlinespace
    \case{case30000\_goc} & A & 1,142,331.61 & fails & inconclusive & 38 & stays \\
     & B & 1,487,045.21 & holds & holds & 16 & stays \\
     & C & 1,487,021.01 & holds & holds & 16 & moves to D \\
     & D & 1,487,014.16 & holds & holds & 16 & stays \\
     & E & 1,487,054.31 & holds & holds & 16 & moves to D \\
    \addlinespace
    \case{case30000\_goc\_\_sad} & A & 1,309,979.07 & fails & inconclusive & 23 & stays \\
     & B & 1,317,260.93 & holds & holds & 0 & moves to C \\
     & C & 1,317,280.38 & fails & holds & 0 & moves to B \\
     & D & 1,317,269.46 & fails & holds & 0 & stays \\
     & E & 1,317,261.81 & holds & holds & 0 & moves elsewhere \\
     & F & 1,317,273.81 & fails & holds & 0 & moves elsewhere \\
    \bottomrule
  \end{tabular}
\end{table}

\paragraph{Stationarity.} Ipopt ends \texttt{LOCALLY\_SOLVED} under the polish options at 25 points, and the stationarity residual measured by \path{second_order.jl} is at most $1.3\times10^{-7}$ there, against a cost gradient of order $6\times10^{3}$ to $1.3\times10^{4}$. At A of \case{case30000\_goc\_\_sad} and A of \case{case20758\_epigrids\_\_api} Ipopt ends \texttt{ALMOST\_LOCALLY\_SOLVED}, its acceptable tolerance, at the same point on every restart, and the residuals are $4.0\times10^{-6}$ and $2.4\times10^{-6}$. These two points are therefore stationary to a looser tolerance than the others.

\paragraph{Second order.} The necessary condition holds to rounding at 25 points. It is inconclusive at A of the two 30,000-bus instances. LICQ fails there, and the reduced Hessian on the strongly active set has negative eigenvalues ($-1.9\times10^{-3}$ on \case{case30000\_goc}, $-0.198$ on \case{case30000\_goc\_\_sad}). They disappear once constraints with slack up to $10^{-3}$, respectively $10^{-5}$, are treated as active. A barrier solution cannot tell whether the constraints in that band are active, so the test cannot decide. Both points are at PGLib's reported objective.

At B and E of \case{case30000\_goc\_\_sad}, LICQ holds and the only zero eigenvalues are the exact symmetries of check~4: directions that shift reactive power, or equal-cost active power, between generators at one bus and change nothing else. On the complement of those directions the reduced Hessian is positive definite, so each of these two points is a strict local minimum up to such shifts. Everywhere else zero eigenvalues remain after the symmetries are removed, or LICQ fails.

\paragraph{No point is a strict minimum.} The reduced Hessian has eigenvalues that are zero to rounding at every point. Some are the exact symmetries of check 4. Others remain after those are removed (the column ``Zeros'' of Table~\ref{tab:checks}). On \case{case179\_goc\_\_sad}, the objective is unchanged, to all printed digits, when the reactive output of generator 2 is fixed up to 0.2~pu away from its value at A or B and the rest is re-optimised. Each file is therefore one representative of a set of equal-cost solutions, and another solver run can return different generator outputs at the same objective. \case{case30000\_goc} has 2,244 zero-cost generators out of 3,526.

\paragraph{Where LICQ fails.} LICQ fails at 7 points. On the two api instances the cause is structural and does not depend on the point. On \case{case20758\_epigrids\_\_api}, three pairs of identical parallel branches are at their thermal limits, so the two limit rows of each pair are identical.  The other five points are A of both 30,000-bus instances and C, D and F of \case{case30000\_goc\_\_sad}.

\paragraph{Default restart.} With default options Ipopt stays at 15 points and leaves 12. It stays at A and B of every instance of Table~\ref{tab:solutions} except B of \case{case30000\_goc\_\_sad}, from which it moves to C, whose cost is $1.5\times10^{-5}$ higher. From C it moves back to B, and from E and F to objectives (1,317,277.71 and 1,317,279.32~\$/h) that are none of the published points. On \case{case30000\_goc} it leaves C and E for D. On \case{case1888\_rte} it leaves C for A, and on \case{case1888\_rte\_\_sad} it leaves \Ap{} for the higher-cost A. On \case{case13659\_pegase\_\_api} it stays at none of the four points. The points of a cluster are thus stationary, but a solver with default options does not reliably hold them, and which of these moves happen depends on the solver options.

\section{Data and code availability}

The points and the scripts are in a public GitHub repository, \url{https://github.com/frederikgeth/pglib-opf-local-optima}. The numbers in this note are the check outputs in \path{results/} at commit \texttt{d09a84a}. Table~\ref{tab:layout} gives the layout. The scripts verify the points; they do not regenerate them from a documented starting point.

\begin{table}[!tb]
  \centering
  \small
  \caption{Repository layout at the time of writing.}
  \label{tab:layout}
  \begin{tabularx}{\textwidth}{@{}L{0.8}L{1.2}@{}}
    \toprule
    Path & Contents \\
    \midrule
    \path{points/<instance>/<X>.json.gz} & PowerModels result for point X: bus vm, va and power-balance multipliers (nodal prices); generator pg, qg; branch flows; objective, solver status and versions \\
    \addlinespace
    \path{points/<instance>/<X>.m.gz} & The same point as a MATPOWER case with the solution written into the bus and gen tables, for non-Julia users \\
    \addlinespace
    \path{points/<instance>/pglib_opf_<instance>_<X>.m.gz} & For some points: the PGLib file, line for line, with the point as it was found written in, before the re-solve that produced the two files above. A header states the run that found it \\
    \addlinespace
    \path{data/SHA256SUMS} & Hashes of the eight PGLib-OPF v23.07 files; the checker downloads each file and stops on a mismatch \\
    \addlinespace
    \path{verify.jl} & Checks 1 to 3 of Section~\ref{sec:verification} for one instance \\
    \addlinespace
    \path{second_order.jl} & Check 4 for one point \\
    \addlinespace
    \path{polish.jl} & Rewrites a point file from an Ipopt re-solve started at the point it holds (polish options, no bound relaxation); the published files were written this way \\
    \addlinespace
    \path{run_all.sh}, \path{results/} & Runs checks 1 to 4 on every point; our own outputs \\
    \addlinespace
    \path{src/common.jl} & Shared code: PGLib download and hash check, reading points, data comparison \\
    \addlinespace
    \path{LICENSE}, \path{points/LICENSE} & BSD 3-clause for the scripts; CC BY 4.0 for the points and outputs \\
    \addlinespace
    \path{Project.toml}, \path{Manifest.toml} & Pinned Julia, PowerModels, JuMP and Ipopt versions \\
    \addlinespace
    \path{.github/workflows/verify.yml} & Continuous integration that re-runs \path{verify.jl} on the instances up to 1,888 buses \\
    \bottomrule
  \end{tabularx}
\end{table}

We release the solutions under CC BY 4.0 and the accompanying scripts under BSD 3-clause. The network data inside the point files is PGLib-OPF's, under its own licence.

\section{Why these solutions matter}
\label{sec:matter}

The points B are solutions on the tools that practice uses, so practitioners can land on them.

\paragraph{No descent direction is found at B.} At each of the seven points B the second-order necessary condition holds to rounding: the reduced Hessian has no negative eigenvalue on the tangent space of the active constraints. LICQ holds at six of them, and fails at B of \case{case20758\_epigrids\_\_api} for the structural reason given above. A local solver that reaches B therefore finds no direction of negative curvature to leave by.

\paragraph{The standard stack keeps them.} Ipopt through PowerModels and JuMP is a common open stack for AC-OPF research. Warm-started from B with default options, as a rolling or real-time OPF would be from its previous solution, it returns B on six instances and stays within B's cluster on the seventh.

\paragraph{The difference is material.} On \case{case1888\_rte}, B raises the load-weighted nodal price by 29\pct{}, from 30.38 to 39.25~\$/MWh, and the load payment from 1.80 to 2.32 million \$/h. The prices are the power-balance multipliers stored with the points, and LICQ holds at both, so they are unique. All flow limits that bind at either point are on transformers.

\paragraph{Benchmarking.} A solver that reports B on these instances returns a stationary point that satisfies the second-order necessary condition, yet looks 0.56\pct{} to 30\pct{} worse in a cost table. Benchmark comparisons on these instances should report which solution was reached, and the library could list the known solutions beside its baseline.

\medskip
We invite readers to find further solutions, or a point cheaper than those listed here, and to contribute them to the repository.

\section{Future work}
\label{sec:future}

The points raise four questions that a companion paper will take up.
\begin{enumerate}
  \item \textbf{Why these instances.} We will examine which physical features of a network make a second solution possible, and whether they can be detected before solving.
  \item \textbf{How solvers choose.} The same solver can return A or B depending on its starting point and options. We will characterise which choices matter and what that implies for reproducible benchmarking.
  \item \textbf{What it means for prices and operations.} Two dispatches with nodal prices 29\pct{} apart raise questions for market clearing, for how operators would notice the higher-cost one, and for whether they could move from B to A without violating a constraint; certificates that OPF feasible spaces are disconnected \citep{narimani2025} could settle the last one.
  \item \textbf{Stronger certificates.} No point is proven globally optimal, and the second-order checks here are in floating point. Closing the gap between A and the best lower bound would settle whether a cheaper point exists, and certificates of other kinds could settle the points where our test is inconclusive.
\end{enumerate}

\section*{Acknowledgments and disclosure of AI use}

The authors conceived and led this research, chose the instances and the verification criteria, and interpreted the results. A generative AI system, Claude (Anthropic), used through the Claude Code agent, assisted in three roles under the authors' direction. As a coding agent, it wrote and ran parts of the solver, verification and analysis scripts. In preparing the data release, it helped export the solution points, write the checker scripts and assemble the repository. In writing, it produced initial drafts of all sections, which the authors then revised.

Point B of \case{case1888\_rte} was the first of these points to be found, and it was not the outcome of an AI-driven search. One of the authors came across it by chance while testing numerical scaling strategies for variables and constraints, when a solve converged to a point of unexpectedly higher cost. That triggered a PGLib-wide run, in which the further points B were obtained. The neighbouring points C and D on \case{case30000\_goc}, and D on \case{case30000\_goc\_\_sad}, were found by re-solving from B with a different interior-point solver (POUNCE \citep{kitchin2026pounce}; we used version~0.13.0, which is not the version that reference describes); C on \case{case30000\_goc\_\_sad} was found when Ipopt with default options was warm-started from B. The points added to the repository on 20 December 2026 (C on \case{case1888\_rte}, \Ap{} on \case{case1888\_rte\_\_sad}, the points of the two api instances, and E and F on the 30,000-bus instances) came from further solver runs by the authors; the header of each \path{pglib_opf_<instance>_<X>.m.gz} file states the run that found the point. A2 on \case{case13659\_pegase\_\_api} was found from A by fixing the voltages of buses 12131, 12132 and 5090 at 1.1~pu, solving, releasing them and polishing.

The authors reviewed, ran and checked all released code and data, confirmed every reported number by re-running the checker against the unmodified PGLib-OPF files, and verified every reference against its source. The authors take full responsibility for the content of this note and the released artefacts. No AI system is listed as an author.

\end{document}